%% file: vertex-transitive.tex
\documentclass[11pt,reqno]{amsart}
\usepackage{microtype}

\calclayout{}

\usepackage[shortlabels]{enumitem}
\setlist[enumerate]{label={(\arabic*)}}

\usepackage{amssymb}
\usepackage{mathtools}
\usepackage[dvipsnames]{xcolor}
\usepackage[colorlinks=true,linkcolor=Maroon,citecolor=OliveGreen]{hyperref}
\hypersetup{
    pdftitle={A sharp dimension bound for the space of Lipschitz harmonic functions on a vertex-transitive graph},
    pdfauthor={Sean Eberhard and Freddie Manners},
    pdfsubject={A sharp dimension bound for the space of Lipschitz harmonic functions on a vertex-transitive graph of weakly polynomial growth},
    pdfkeywords={Lipschitz harmonic functions, vertex-transitive graphs, polynomial growth, entropy, Kleiner's theorem, Gromov's theorem}
}
\usepackage{bookmark}
\usepackage[abbrev,shortalphabetic]{amsrefs}  

\renewcommand{\qedhere}{\GenericError{}{qedhere plays up with autonum}{}{}}
\usepackage{tikz}

\usepackage[norefs, nocites]{refcheck}

\makeatletter
\newcommand{\refcheckize}[1]{%
  \expandafter\let\csname @@\string#1\endcsname#1%
  \expandafter\DeclareRobustCommand\csname relax\string#1\endcsname[1]{%
    \csname @@\string#1\endcsname{##1}\wrtusdrf{##1}}%
  \expandafter\let\expandafter#1\csname relax\string#1\endcsname
}
\makeatother

\refcheckize{\cref}
\refcheckize{\Cref}

\numberwithin{equation}{section}

\usepackage[capitalize,nameinlink]{cleveref}
\crefname{equation}{}{}
\newtheorem{theorem}{Theorem}[section]
\newcommand{\newthm}[2]{
    \newtheorem{#1}[theorem]{#2}
    \AddToHook{env/#1/begin}{\crefalias{theorem}{#1}}
}
\newthm{lemma}{Lemma}
\newthm{proposition}{Proposition}
\newthm{corollary}{Corollary}
\theoremstyle{definition}

\theoremstyle{remark}
\newtheorem*{remarks}{Remarks}
\newthm{remark}{Remark}

\renewcommand{\phi}{\varphi}
\renewcommand{\bar}{\overline}

\newcommand\opr[1]{\operatorname{#1}}

\def\R{\mathbf{R}}

\def\Z{\mathbf{Z}}

\def\Aut{\opr{Aut}}

\def\P{\mathbf{P}}
\def\E{\mathbf{E}}

\def\Cay{\opr{Cay}}

\def\Erg{\mathcal{E}}
\def\U{\mathcal{U}}

\newcommand\br[1]{{\left(#1\right)}}
\newcommand\floor[1]{\left\lfloor{#1}\right\rfloor}
\newcommand\ceil[1]{\left\lceil{#1}\right\rceil}

\newcommand{\ip}[2]{\langle#1,#2\rangle}

\newcommand{\Lip}[1]{\left\|#1\right\|_{\opr{Lip}}}
\def\supp{\opr{supp}}

\newcommand\KL[2]{D\br{#1 \parallel{} #2}}

\def\H{\mathcal{H}_{\opr{Lip}}}

\usepackage{todonotes}

\newif\ifstationaryappendix

\begin{document}

    \title[Kleiner's theorem for vertex-transitive graphs]
    {A sharp dimension bound for the space of Lipschitz harmonic functions on a vertex-transitive graph}

    \author{Sean Eberhard}
    \address{Sean Eberhard, Mathematics Institute, Zeeman Building, University of Warwick, Coventry~CV4~7AL, UK}
    \email{sean.eberhard@warwick.ac.uk}

    \author{Freddie Manners}
    \address{Freddie Manners, UCSD Department of Mathematics, 9500 Gilman Drive \#0112, La Jolla CA 92093, USA}
    \email{fmanners@ucsd.edu}

    \thanks{SE is supported by the Royal Society through a University Research Fellowship (URF\textbackslash{}R1\textbackslash{}221185). FM is supported by a Sloan Fellowship.}

    \begin{abstract}
        Kleiner gave a new proof of Gromov's theorem on groups of polynomial growth by demonstrating directly that the space of Lipschitz harmonic functions on an infinite finitely generated group of polynomial growth contains nonconstant functions and is finite-dimensional.
        In this paper, adapting some ideas of Ozawa, we present a new and shorter proof of Kleiner's finite-dimensionality theorem.
        For a vertex-transitive graph $\Gamma$ of weakly polynomial growth of degree $d$, our proof gives the optimal bound
        $\dim \H(\Gamma) \le d+1$, while Kleiner's original argument gives only an exponential bound.
    \end{abstract}

    \maketitle


    \section{Introduction}

    The celebrated theorem of Gromov~\cite{gromov} states that finitely generated groups of polynomial growth are virtually nilpotent.
    This theorem has since influenced many areas of geometric group theory and related fields.
    While Gromov relied on the solution to Hilbert's fifth problem, Kleiner~\cite{kleiner} (building on ideas of Colding--Minicozzi) later gave a new proof by examining the space of Lipschitz harmonic functions on an infinite group of polynomial growth, and using this space to exhibit a finite-dimensional linear representation with infinite image.
    The proof of Gromov's theorem is completed by appealing to the Tits alternative and applying induction on the degree of polynomial growth.
    More recently, Ozawa~\cite{ozawa} gave a functional-analytic proof of Gromov's theorem based on reduced cohomology, Shalom's property $\mathcal{H}_\textup{FD}$, and entropy arguments.

    In this paper we give a new short proof of Kleiner's theorem on the finite-dimensionality of the space of Lipschitz harmonic functions,
    and moreover we obtain an optimal dimension bound. Our method borrows some ideas from the work of Ozawa but applies them directly in the concrete context of Lipschitz harmonic functions.
    Our primary motivation was to obtain quantitative variants of Kleiner's theorem suitable for use in the finitary approach of Shalom--Tao~\cite{shalom-tao}, and thereby to improve the known lower bounds for the growth of non-virtually-nilpotent groups.
    In a companion paper~\cites{EM-growth,EM-growth-lean}, we achieve this goal by further developing the ideas presented here.
    Independently, Gupta~\cite{gupta_2026_25223354} has obtained similar results.

    The present paper gives a self-contained account of the infinitary argument, yielding the optimal dimension bound for Lipschitz harmonic functions on vertex-transitive graphs of weakly polynomial growth.
    It thus provides both a short route to Gromov's theorem and an introduction to the quantitative arguments of~\cite{EM-growth}.

    We work in the setting of an arbitrary vertex-transitive weighted graph, as the proof is no more difficult in this more general context, and indeed some aspects are clarified.
    Fix a connected, locally finite, vertex-transitive weighted graph $\Gamma$.
    By this phrase we mean that $\Gamma$ is a connected $r$-regular graph for some $r < \infty$, there is an assigned edge weight function $\nu : E(\Gamma) \to [0,1]$, and there is a subgroup $G \le \Aut(\Gamma)$ acting transitively on $V(\Gamma)$ and satisfying
    \[
        \nu(gv, gw) = \nu(v, w) \qquad (g \in G,\ vw \in E(\Gamma)).
    \]
    (For visual clarity we write $\nu(v,w)$ rather than $\nu(vw)$; it is implicit that $\nu(v,w) = \nu(w,v)$.)
    The edge weight $\nu$ is assumed to satisfy $\nu(e) > 0$ for all $e \in E(\Gamma)$ and
    \[
        \sum_{w \in N_\Gamma(v)} \nu(v,w) = 1 \qquad (v \in V(\Gamma)),
    \]
    where $N_\Gamma(v) = \{w \in V(\Gamma) : w \sim v\}$ denotes the neighbourhood of $v \in V(\Gamma)$.
    Commonly we consider uniform edge weights $\nu(e) = 1/r$.
    In general we define the \emph{ellipticity} of $\nu$ to be $\alpha = \max_{e \in E(\Gamma)} 1/\nu(e)$, and we note $\alpha = r$ in the case of uniform edge weights.

    The motivating case is $\Gamma = \Cay(G,S)$ where $G$ is a finitely generated group, $S=S^{-1}$ is a symmetric finite generating set not containing the identity, and
    \[
        V(\Gamma) = G, \qquad E(\Gamma) = \{ \{g, gs\} \colon g \in G,\, s \in S\},
    \]
    so that $G$ acts vertex-transitively on $\Gamma$ on the left by graph automorphisms.
    Here $r = |S|$.
    Given an arbitrary symmetric probability measure $\mu$ on $G$ with support $S$, we may set $\nu(g,gs) = \mu(s)$; note the $G$-action preserves $\nu$.
    The simplest choice is to take $\mu(s) = 1/|S|$ for all $s \in S$, which yields uniform edge weights $\nu(e)=1/|S|$ for all $e \in E(\Gamma)$ as above.
    The reader will lose nothing essential by working exclusively in this case, if preferred.

    A function $f : V(\Gamma) \to \R$ is called \emph{Lipschitz} if
    \[
        \Lip{f} \coloneqq \sup_{vw \in E(\Gamma)} |f(v) - f(w)| < \infty
    \]
    and \emph{harmonic} if
    \[
        f(v) = \sum_{w \sim v} \nu(v, w) f(w) \qquad (v \in V(\Gamma)).
    \]
    Let $\H(\Gamma)$ denote the space of Lipschitz harmonic functions on $\Gamma$.
    Note $\H(\Gamma)$ includes the one-dimensional space of constant functions $V(\Gamma) \to \R$.

    Finally, let $B_\Gamma(v, n)$ denote the ball of radius $n$ around a vertex $v \in V(\Gamma)$ and write $b(n) := |B_\Gamma(v, n)|$.
    Note that, by vertex-transitivity, $b(n)$ is indeed independent of $v$, as the notation suggests.
    We say that $\Gamma$ has \emph{weakly polynomial growth of degree $d$} if
    \[
        d = \liminf_{n \to \infty} (\log b(n) / \log n) < \infty.
    \]

    Our main result is the following.
    \begin{theorem}%
        \label{thm:main}
        Suppose $\Gamma$ is a connected, locally finite, vertex-transitive weighted graph with weakly polynomial growth of degree $d$.
        Then
        \[
            \dim \H(\Gamma) \le d + 1.
        \]
    \end{theorem}

    \begin{remarks}
      \leavevmode
      \begin{enumerate}[wide]
        \item The bound $\dim \H(\Gamma) \le d+1$ is optimal in view of the standard Cayley graph of $\Z^d$, for example.
        \item In the other direction, we have $\dim \H(\Gamma) > 1$ whenever $\Gamma$ is infinite (at least for uniform edge weights). For this result, see the original argument of Kleiner~\cite{kleiner}*{\S4}, Lee--Peres~\cite{lee--peres}, or Shalom--Tao~\cite{shalom-tao}*{\S6}.
        The last was recently adapted to the vertex-transitive setting in~\cite{ABGK}.
        \item Kleiner's proof that $\dim \H(\Gamma) < \infty$ applies more generally when the space of Lipschitz harmonic functions is replaced by the space of harmonic functions $f \colon V(\Gamma) \to \R$ obeying a polynomial growth condition
        \[
            |f(v)| = O(d_\Gamma(v,v_0)^k)
        \]
        for any fixed exponent $k$ (where $v_0 \in V(\Gamma)$ is any fixed vertex).
        We do not know how to adapt our proof to this more general setting.
        Kleiner's argument can also be generalized to arbitrary vertex-transitive graphs, as here.
        \item
        For Cayley graphs of groups of polynomial growth, the same bound
        also follows, less directly, from a result of Alexopoulos~\cite{alexopoulos} (see also~\cite{MPTY}): Gromov's theorem implies that the group $G$ has a finite-index nilpotent subgroup $N$, and then every Lipschitz harmonic function on $G$ can be identified with an affine-linear function on the abelianization $N^\textup{ab} = N / N'$. Thus $\dim \H(\Gamma) - 1$ is the torsion-free rank of $N^\textup{ab}$, which is at most $d$ by the Bass--Guivarc'h formula.
        Furthermore it is likely that Trofimov's extension of Gromov's theorem~\cite{trofimov} may be used to extend this argument to arbitrary vertex-transitive graphs.
        Our proof avoids this deep structure theory.

        \unless\ifstationaryappendix
        \item The method of proof underlying \Cref{thm:main} is versatile.
        For example, directed graphs may be handled with minor adjustments.
        The same general strategy also appears to be applicable to ``random stationary graphs'' of polynomial growth in the sense of~\cite{BDKY-disorder}.
        We have chosen not to explore such extensions here.
        \fi

        \ifstationaryappendix
        \item In \Cref{sec:stationary-environments} we extend the argument to
        stationary random environments in the sense of~\cite{BDKY-disorder}.
        The general result does not require reversibility and gives an expected
        dimension bound in terms of the incremental entropy.  Under uniform
        quenched polynomial growth and a mild reversibility hypothesis, it
        gives the same sharp bound $d+1$.  This applies, for example, to the
        degree-biased stationary version of the infinite supercritical
        bond-percolation cluster.
        \fi

      \end{enumerate}
    \end{remarks}

    \subsection*{Summary of AI support}%

    The basic idea in this paper was discovered by the authors in the traditional way, and indeed versions of the manuscript were circulated privately as early as 2022.
    Earlier versions stated and proved the weaker linear bound $\dim \H(\Gamma) \le 4 \alpha r d + 1$.
    Our primary motivation was always to obtain sharper forms of the apparently critical ingredients in the work of Shalom--Tao on finitary Gromov.
    However, the advent of modern AI tools has dramatically changed the environment,
    both enabling and forcing us to move faster.
    The use of AI was invaluable not only for proofreading but also for investigating refinements and extensions.
    Among these refinements is the improvement of $4 \alpha r d + 1$ to the optimal value $d+1$ stated above, which in turn proved critical for our primary goal of improving the result of Shalom--Tao.

    \section{Entropy toolkit}

    We briefly recall the entropy notation and identities used below; see e.g.\ Gray~\cite{gray} for further background.
    The \emph{entropy} of a finitely supported probability measure $\mu$ on a set $\Omega$ is
    \[
        H(\mu) = \sum_{x \in \supp(\mu)} \mu(x) \log (1 / \mu(x)).
    \]
    All logarithms are natural.
    For another such measure $\nu$, the \emph{relative entropy} (or Kullback--Leibler divergence) of $\mu$ with respect to $\nu$ is
    \[
        \KL\mu\nu = \sum_{x \in \supp(\mu)} \mu(x) \log\frac{\mu(x)}{\nu(x)},
    \]
    with $\KL\mu\nu = \infty$ if $\supp(\mu)\nsubseteq\supp(\nu)$.
    Relative entropy is always nonnegative.

    For a finitely supported random variable $X$, write $\mu_X$ for its law and $H[X]=H(\mu_X)$.
    For jointly distributed random variables $X,Y$, we write $H[X,Y]=H[(X,Y)]$ and let $\mu_{X\mid Y=y}$ denote the conditional law of $X$ given $Y=y$.
    The \emph{conditional entropy} is
    \[
        H[X\mid Y]
        = \sum_{y\in\supp(\mu_Y)}\mu_Y(y)H(\mu_{X\mid Y=y})
        = H[X,Y]-H[Y],
    \]
    where the second equality is the entropy chain rule.
    The \emph{mutual information} of $X$ and $Y$ is
    \[
        I[X;Y] = H[X]+H[Y]-H[X,Y] = H[X]-H[X\mid Y].
    \]
    It is related to relative entropy by
    \begin{equation}
        \label{eq:mutual-info-and-KL}
        I[X;Y] = \sum_{y\in\supp(\mu_Y)}\mu_Y(y)\KL{\mu_{X\mid Y=y}}{\mu_X}.
    \end{equation}
    In particular, $I[X;Y]\ge0$, or equivalently $H[X,Y]\le H[X]+H[Y]$; this is \emph{entropy subadditivity}.
    The conditional form, \emph{submodularity}, states that, for jointly distributed $X,Y,Z$,
    \[
        H[X\mid Y,Z]\le H[X\mid Z],
        \qquad\text{or equivalently}\qquad
        I[X;(Y,Z)]\ge I[X;Z].
    \]

    The key entropy estimate was used implicitly in~\cite{ozawa}*{\S3--4} and formulated explicitly in~\cite{BDCKY}*{Appendix~A}.
    We will use the following sharpened form of \cite{BDCKY}*{Lemma~17}.

    \begin{lemma}
        \label{lem:KL-bound}
        Let $X$ and $Y$ be random variables supported on some finite set
        $\Omega$, with laws $\mu$ and $\nu$ respectively.
        Let $f : \Omega \to \R$ be a real-valued function. Then
        \[
            \br{\E[f(X)]-\E[f(Y)]}^2
            \le 2 \KL\mu\nu
            \br{\tfrac13\E[f(X)^2]+\tfrac23\E[f(Y)^2]}.
        \]
    \end{lemma}
    \begin{proof}
        We may assume $\supp(\mu)\subseteq\supp(\nu)$, since the inequality is trivial if $\KL\mu\nu = \infty$, and we may also assume $\Omega = \supp(\nu)$.

        Let $\mu_t = (1-t) \nu + t \mu$ for $0 \le t \le 1$, and consider
        \[
            F(t) = \KL{\mu_t}{\nu} = \sum_{x\in\Omega} \mu_t(x) \log \frac{\mu_t(x)}{\nu(x)}.
        \]
        Then $F(0) = F'(0) = 0$, and
        \[F''(t) = \sum_{x \in \Omega} (\mu(x) - \nu(x))^2 / \mu_t(x).\]
        In particular, $F''(t)$ is convex, since it is a sum of convex functions.
        Hence, by Jensen's inequality,
        \begin{align*}
            \KL\mu\nu
            =F(1)
            =\int_0^1(1-t)F''(t)\,dt
            &=\frac12\int_0^1 2(1-t)F''(t)\,dt\\
            &\ge \frac12 F''\br{
                \int_0^1 2t(1-t)\,dt
            }
            =\frac12 F''(1/3).
        \end{align*}
        Thus $F''(1/3) \le 2 \KL\mu\nu$.

    Now, by Cauchy--Schwarz with respect to $\mu_{1/3}$ we have
    \begin{align*}
        \br{\E[f(X)]-\E[f(Y)]}^2
        &=\br{\sum_{x\in\Omega}f(x)(\mu(x) - \nu(x))}^2\\
        &\le
        \br{\sum_{x\in\Omega}
            \frac{(\mu(x) - \nu(x))^2}{\mu_{1/3}(x)}}
        \br{\sum_{x\in\Omega}
            f(x)^2\mu_{1/3}(x)}\\
        &=F''\br{1/3}
        \br{
            \tfrac13\E[f(X)^2]+\tfrac23\E[f(Y)^2]
        }.
    \end{align*}
    Since $F''(1/3) \le 2 \KL\mu\nu$, this completes the proof.
\end{proof}

    \section{Entropy of the random walk}

    Now consider a connected, locally finite, vertex-transitive weighted graph $\Gamma$ as in the introduction.
    For $v \in V(\Gamma)$, let \(X_0^v, X_1^v, X_2^v, \dots\) denote the random walk on $\Gamma$ based at $v$ and associated with $\nu$, i.e., the Markov chain defined by $X_0^v = v$ and transition probabilities
    \[
        \P(X_n^v = w \mid X_{n-1}^v = u) = \nu(u, w) \qquad (w \in N_\Gamma(u)).
    \]
    Let $\mu_n^v$ be the law of $X_n^v$.

    Since $\Gamma$ is vertex-transitive, the measures $\mu_n^v$ and $\mu_n^w$ are the same up to an automorphism of $\Gamma$. In particular $H(\mu_n^v)$ does not depend on $v$, so we may define $H_n = H(\mu_n^v)$.
    It follows directly that $H\bigl[X_{n+k}^v \mid X_k^v\bigr] = H_n$ for any $n,k \ge 0$ and $v \in V(\Gamma)$, as $(X_{n+k}^v \mid X_k^v=w)$ has law $\mu_n^w$.
    The \emph{incremental entropy} of the random walk is $h(n) = H_n - H_{n-1}$. Note that
    \begin{equation}
        \label{eq:mutual-info-walk}
        I[X_n^v ; X_1^v] = H[X_n^v] - H[X_n^v \mid X_1^v] = H_n - H_{n-1} = h(n).
    \end{equation}
%

    By subadditivity and \cref{eq:mutual-info-walk}, $h(n) \ge 0$.
    Moreover, for $n \ge 2$, submodularity and the Markov property give
    \[
        h(n)
        = I[X_n^v;X_1^v]
        \le I[(X_{n-1}^v,X_n^v);X_1^v]
        = I[X_{n-1}^v;X_1^v]
        = h(n-1).
    \]
    Thus $h(n)$ is nonnegative, monotonically decreasing, and hence convergent.
    Also,
    \begin{equation}
        \label{eq:h-bound}
        \lim_{n \to \infty} h(n) = \lim_{n \to \infty} H_n / n \le \lim_{n \to \infty} \log b(n) / n .
    \end{equation}
    The last inequality holds because $H_n \le \log b(n)$ (since $X_n^v$ is supported on $B_\Gamma(v,n)$).

    Similarly,
    \begin{equation}
        \label{eq:nh-bound}
        \liminf_{n \to \infty} n h(n)
        \le \liminf_{n \to \infty} H_n / \log n
        \le \liminf_{n \to \infty} \log b(n) / \log n .
    \end{equation}
    Indeed, if $h(n) \ge c/n$ for some constant $c > 0$ and all sufficiently large $n$ then
    \(
        H_n = \sum_{m=1}^n h(m) \ge c \log n - O(1)
    \)
    for all $n$, which implies $\liminf (H_n / \log n) \ge c$. The second inequality of~\cref{eq:nh-bound} holds exactly as in~\cref{eq:h-bound}.

    \begin{remark}
        There are examples, such as the Cayley graph of the lamplighter group $G = C_2 \wr \Z$, for which $\lim h(n) = 0$ while $\lim \log b(n) / n > 0$.
        Thus the inequality~\cref{eq:h-bound} is not sharp, even qualitatively.
        On the other hand, for uniform edge weights,~\cref{eq:nh-bound} is qualitatively sharp: $\liminf n h(n) < \infty$ if and only if $\liminf (\log b(n) / \log n) < \infty$.
        Indeed, if $n h(n) \le C$ then $H_{2n} - H_n = \sum_{m=n+1}^{2n} h(m) \le n h(n) \le C$.
        If this holds for infinitely many $n$ and a fixed constant $C$ then $\Gamma$ has polynomial growth by~\cite{blachar2026}*{Theorem~1.3}.
        This answers a side question in~\cite{ozawa}.
    \end{remark}

    We now sharpen the latter inequality in \cref{eq:nh-bound} by a factor of $2$ and show that the resulting bound is exact.
    The upper bound is a consequence of the Carne--Varopoulos bound~\cite{carne} for a symmetric Markov chain, namely
    \begin{equation}
        \label{eq:carne-varopoulos}
        \mu_n^v(w) \le 2 \exp\br{- \frac{d_\Gamma(v,w)^2}{2n}}.
    \end{equation}
    Under weakly polynomial growth, this gives localization on balls of radius $n^{1/2+o(1)}$ along a sequence of times tending to infinity.
    This argument is similar to the proof of the entropy--speed inequality $h \ge \ell^2 / 2$ (see Lalley~\cite{lalley}*{Corollary~4.1.2}).
    The lower bound was noted in \cite{ozawa}*{\S3} in the case of Cayley graphs, and the argument extends to vertex-transitive graphs.
    The lower bound is not needed in the next section but it is included for completeness.

    \begin{proposition}
        \label{prop:CV}
        $\liminf_{n \to\infty} H_n / \log n = \frac12 \liminf_{n \to \infty} \log b(n) / \log n$.
    \end{proposition}
    \begin{proof}
        Let $d = \liminf_{n \to \infty} \log b(n) / \log n$.
        If $\Gamma$ is finite then $H_n / \log n \to 0$ and $d = 0$, so assume $\Gamma$ is infinite.

        For the upper bound, we may assume $d < \infty$.
        Choose integer radii $R\to\infty$ such that $\log b(R) / \log R \to d$. Let
        \[
        \beta = b(R) = R^{d+o(1)}, \qquad n = \floor{\frac{R^2}{8\log \beta}} = R^{2 + o(1)}.
        \]
        Also note $\beta \ge R + 1$ since $\Gamma$ is infinite and connected.
        For $i\ge1$, let
        \[
        S_i = B_\Gamma(v, iR)\setminus B_\Gamma(v, (i-1)R),
        \qquad
        q_i = \P(X_n^v\in S_i).
        \]
        Since $B_\Gamma(v, s+t)$ is covered by the balls of radius $t$ centered at the points of $B_\Gamma(v, s)$, it follows that $b(s+t) \le b(s)b(t)$ for all integers $s, t \ge 0$.
        Iterating this,
        \begin{equation}
            \label{eq:ball-submultiplicativity}
            b(iR) \le b(R)^i = \beta^i \qquad (i \ge 0).
        \end{equation}
        Hence Carne--Varopoulos~\cref{eq:carne-varopoulos} gives
        \[
        q_i
        \le 2 \beta^i \exp\br{-\frac{(i-1)^2R^2}{2n}}
        \le 2 \beta^{i-4(i-1)^2}.
        \]
        It follows that, with $q = \P(X_n^v\notin B_\Gamma(v,R))$,
        \begin{equation}
            \label{eq:walk-tail}
            q = \sum_{i \ge 2} q_i = O(\beta^{-2}).
        \end{equation}
        By \cref{eq:ball-submultiplicativity},
        \[
        \log b(n) \le \ceil{n/R}\log \beta \le R/8 + \log \beta = O(\beta),
        \]
        since $\beta \ge R+1$.

        Let $Y$ be the indicator of the event that $X_n^v \in B_\Gamma(v, R)$. Then, since $X_n^v$ is supported on $B_\Gamma(v,n)$, the entropy chain rule and \cref{eq:walk-tail} give
        \begin{align*}
            H_n &= H[X_n^v] = H[Y] + H[X_n^v \mid Y] \\
            &\le H((1-q,q)) + (1-q) \log \beta + q \log b(n) \\
            &= \log \beta + o(1)
            = (d + o(1)) \log R = (d/2 + o(1)) \log n.
        \end{align*}
    
        For the lower bound, fix $0 < e < d$, so that $b(R) \ge c_e R^e$ for all $R \ge 1$.
        Then $\mu_{2n}^v(v) \le C_e n^{-e/2}$ by \cite{lyons-oveis-gharan}*{Theorem~6.1} applied to the two-step walk.
        By Jensen's inequality and symmetry,
        \[
            H_n \ge -\log\sum_w \mu_n^v(w)^2
            = -\log\mu_{2n}^v(v)
            \ge \frac{e}2\log n - O_e(1).
        \]
        Taking the supremum over $e < d$ proves the lower bound, including when $d = \infty$.
        This completes the proof.
    \end{proof}

    \section{Lipschitz harmonic functions}

    We now turn to \Cref{thm:main}.
    Let $\Gamma$ be a connected, $r$-regular, vertex-transitive weighted graph as in the introduction, with edge weighting $\nu$ and ellipticity $\alpha = \max_{e \in E(\Gamma)} 1/\nu(e)$.
    Assume $\Gamma$ has weakly polynomial growth of degree $d$.
    We will prove
    \begin{equation}
        \label{eq:main-delta-weak}
        \dim \H(\Gamma) \le 2 \delta + 1, \qquad \text{where}~\delta = \liminf_{n \to \infty} n h(n).
    \end{equation}
    Now \cref{eq:nh-bound} and \cref{prop:CV} give $\delta \le d/2$, so this implies \Cref{thm:main}.

    Let $V = \H(\Gamma)$ and $W = V / \R$, where $\R \subseteq V$ denotes the subspace of constant functions.
    The \emph{Lipschitz seminorm} of a function $f \in V$ is
    \[
        \Lip{f} = \sup_{vw \in E(\Gamma)} |f(w) - f(v)|.
    \]
    Clearly $\Lip{f} = 0$ if and only if $f$ is constant, so $\Lip\cdot$ defines a genuine norm on $W$, and $(W, \Lip\cdot)$ is complete, so $(W, \Lip\cdot)$ is a Banach space.
    The idea of the proof of \Cref{thm:main} is to show that $\Lip\cdot$ is actually equivalent to a natural inner product norm, which we can use to show that $W$ is finite-dimensional.

    For $v \in V(\Gamma)$ write $v=X_0^v, X_1^v,X_2^v,\dots$ for the random walk on $\Gamma$ starting from $v$.
    For real-valued functions $f_1, f_2 : V(\Gamma) \to \R$, consider the positive semidefinite bilinear forms
    \begin{align*}
        \Erg_n^v(f_1, f_2)
        &= \E\left[(f_1(X_n^v) - f_1(X_{n-1}^v)) (f_2(X_n^v) - f_2(X_{n-1}^v))\right],\\
        \ip{f_1}{f_2}_{n,v}
        &= \frac1n \E\left[(f_1(X_n^v) - f_1(X_0^v)) (f_2(X_n^v) - f_2(X_0^v))\right].
    \end{align*}
    We will abbreviate $\Erg_n^v(f,f)$ to $\Erg_n^v(f)$ and $\Erg_1^v$ to $\Erg^v$. The seminorm induced by $\ip\cdot\cdot_{n,v}$ is denoted $\|\cdot\|_{n,v}$. We also define
    \[
        \|f\|_{\Erg,\infty} = \sup_{v \in V(\Gamma)} \Erg^v(f)^{1/2}.
    \]
    Then we have the basic relationships
    \[
        \|f\|_{\Erg,\infty} \le \Lip{f} \le \alpha^{1/2} \|f\|_{\Erg,\infty},
        \qquad
        \Erg_n^v(f) = \E \left[\Erg^{X_{n-1}^v}(f)\right] \le \|f\|_{\Erg,\infty}^2
    \]
    for any $f : V(\Gamma) \to \R$, $v \in V(\Gamma)$, and $n \ge 1$.
    Furthermore, if $f_1$ and $f_2$ are harmonic then
    \begin{equation}
        \label{eq:pythagoras}
        \ip{f_1}{f_2}_{n,v}
        = \frac1n \br{\E[f_1(X_n^v) f_2(X_n^v)] - f_1(v) f_2(v)}
        = \frac1n\sum_{i=1}^n \Erg_i^v(f_1, f_2).
    \end{equation}
    In particular, for all $f \in V$, $v \in V(\Gamma)$, and $n \ge 1$, we have
    \begin{equation}
        \label{eq:norm_{n,v}-bound}
        \|f\|_{n,v} \le \|f\|_{\Erg,\infty} \le \Lip{f}.
    \end{equation}

    Let $(n_i)_{i \ge 1}$ be a strictly increasing sequence such that $n_i h(n_i) \to \delta$ as $i \to \infty$.
    Pick a nonprincipal ultrafilter $\U$ containing $\{n_i : i \ge 1\}$.
    In view of \cref{eq:norm_{n,v}-bound}, we may define
    \[
        \ip{f_1}{f_2}_{\U,v}
        = \lim_{n\to\U} \ip{f_1}{f_2}_{n,v}
        \qquad (f_1, f_2 \in V).
    \]
    From the first equality in \cref{eq:pythagoras} we have the alternative expression
    \[
        \ip{f_1}{f_2}_{\U,v} = \lim_{n\to\U} \frac1n \E\left[f_1(X_n^v) f_2(X_n^v)\right].
    \]
    Observe that $\ip\cdot\cdot_{\U,v}$ is again a semidefinite bilinear form.

    It is also useful to consider the entropy of $X_{n-1}^w$ relative to $X_n^v$ for an ordered pair $(v, w)$ of adjacent vertices $w \sim v$. It follows from \cref{eq:mutual-info-walk} and \cref{eq:mutual-info-and-KL} that
    \[
        h(n) = I[X_n^v ; X_1^v] = \sum_{w \in N_\Gamma(v)} \nu(v, w) \KL{\mu_{n-1}^w}{\mu_n^v}.
    \]
    In particular, by ellipticity,
    \(
        \KL{\mu_{n-1}^w}{\mu_n^v} \le \alpha h(n).
    \)
    Thus we may define
    \[
        \delta_{vw} = \lim_{n\to\U} n \KL{\mu_{n-1}^w}{\mu_n^v},
    \]
    and we have the basic relationship
    \begin{equation}
        \label{eq:delta-average}
        \delta = \sum_{w \sim v} \nu(v,w) \delta_{vw} \qquad (v \in V(\Gamma)).
    \end{equation}

    Specializing \Cref{lem:KL-bound} to this context gives
    \begin{equation}
        \label{eq:HCS-spec}
        \br{\E[f(X_{n-1}^w)] - \E[f(X_n^v)]}^2 \le 2 \KL{\mu_{n-1}^w}{\mu_n^v} \br{\tfrac13\E[f(X_{n-1}^w)^2] + \tfrac23\E[f(X_n^v)^2]}
    \end{equation}
    for any function $f : V(\Gamma) \to \R$, edge $vw \in E(\Gamma)$, and integer $n \ge 1$.

    \begin{lemma}%
        \label{lem:norm-root-independence}
        Assume $\lim_{n \to \infty} h(n) = 0$ (which holds if $\delta<\infty$).
        Then the bilinear form $\ip\cdot\cdot_{\U,v}$ is independent of the root $v \in V(\Gamma)$.
    \end{lemma}
    \begin{proof}
        Fix $f \in V$ and define $F \colon V(\Gamma) \to \R$ by $F(v) = \Erg^v(f)$.
        Then
        \[
            \|F\|_\infty = \|f\|_{\Erg,\infty}^2, \qquad
            \E\left[F(X_n^v)\right] = \Erg_{n+1}^v(f).
        \]
        Let $vw \in E(\Gamma)$.
        Applying \Cref{eq:HCS-spec} to $F$ gives
        \[
            \br{\Erg_n^w(f) - \Erg_{n+1}^v(f)}^2
            \le 2 \KL{\mu_{n-1}^w}{\mu_n^v} \|f\|_{\Erg,\infty}^4
            \le 2 \alpha h(n) \|f\|_{\Erg,\infty}^4.
        \]
        Letting $n\to\infty$, we get
        \(\Erg_n^w(f) - \Erg_{n+1}^v(f) \to 0\).
        By~\cref{eq:pythagoras} it follows that
        \[
            |\|f\|_{n,w}^2 - \|f\|_{n,v}^2| \le \frac{2 \|f\|_{\Erg,\infty}^2}n + \frac1n \sum_{i=1}^{n-1} |\Erg_i^w(f) - \Erg_{i+1}^v(f)| \longrightarrow 0
        \]
        as $n \to \infty$.
        Thus $\ip{f}{f}_{\U,v} = \ip{f}{f}_{\U,w}$ for all $vw \in E(\Gamma)$, and hence for all $v, w \in V(\Gamma)$ since $\Gamma$ is connected.
        By polarization we have $\ip{f_1}{f_2}_{\U,v} = \ip{f_1}{f_2}_{\U,w}$ for all $f_1, f_2 \in V$ and $v, w \in V(\Gamma)$.
    \end{proof}

    In view of \Cref{lem:norm-root-independence} we may define
    \[
        \ip{f_1}{f_2}_\U = \ip{f_1}{f_2}_{\U,v}, \qquad \|f\|_\U = \ip{f}{f}_\U^{1/2} \qquad (f_1, f_2, f \in V).
    \]
    Our next claim is that $\ip\cdot\cdot_\U$ controls the Lipschitz norm. In particular, this implies that $\ip\cdot\cdot_\U$ is a genuine inner product on $W$ and $W$ is a Hilbert space.

    \begin{proposition}%
        \label{prop:U-is-positive-definite}
        For $f \in V$ and $vw \in E(\Gamma)$ we have
        \begin{equation}
            \label{eq:lip-control}
            (f(w) - f(v))^2 \le 2 \delta_{vw} \|f\|_\U^2.
        \end{equation}
        In particular,
        \begin{equation}
            \label{eq:erginf-equiv}
            \|f\|_\U^2 \le \|f\|_{\Erg,\infty}^2 \le 2\delta\|f\|_\U^2.
        \end{equation}
    \end{proposition}
    \begin{proof}
        For $f \in V$, harmonicity and \cref{eq:HCS-spec} give
        \begin{align*}
            (f(w) - f(v))^2
            &\le 2 \KL{\mu_{n-1}^w}{\mu_n^v} \br{\tfrac13\E[f(X_{n-1}^w)^2] + \tfrac23\E[f(X_n^v)^2]} \\
            &= 2 \br{n\KL{\mu_{n-1}^w}{\mu_n^v}} \br{\frac1{3n}\E[f(X_{n-1}^w)^2] + \frac2{3n}\E[f(X_n^v)^2]}.
        \end{align*}
        Now $\E[f(X_{n-1}^w)^2] = \E[f(X_n^w)^2] - \Erg_n^w(f)$ and $|\Erg_n^w(f)| \le \|f\|_{\Erg,\infty}^2$, so by letting $n\to\U$ and using \Cref{lem:norm-root-independence} we get \cref{eq:lip-control}.

        Now consider \cref{eq:erginf-equiv}.
        The first inequality is immediate from~\cref{eq:norm_{n,v}-bound}.
        For the second, we have
        \[
            \Erg^v(f)
            = \sum_{w \sim v} \nu(v, w) |f(w) - f(v)|^2
            \le \sum_{w \sim v} 2 \nu(v, w) \delta_{vw} \|f\|_\U^2 = 2 \delta \|f\|_\U^2,
        \]
        and taking the supremum over $v \in V(\Gamma)$ gives the claim.
    \end{proof}

    We can now complete the proof of \cref{eq:main-delta-weak}.
    The previous proposition establishes that $W$ is a Hilbert space with respect to $\ip\cdot\cdot_\U$.
    Let $f_1, \dots, f_k \in W$ be $\U$-orthonormal.
    For $vw \in E(\Gamma)$, let $\phi_{vw} \in W^*$ denote the edge functional
    \[
        \phi_{vw}(f) = f(w) - f(v).
    \]
    From \cref{eq:lip-control}, $\|\phi_{vw}\|_{W^*}^2 \le 2 \delta_{vw}$.
    Applying Bessel's inequality,
    \[
        \sum_{j=1}^k (f_j(w) - f_j(v))^2 = \sum_{j=1}^k \phi_{vw}(f_j)^2 \le 2 \delta_{vw}.
    \]
    Now averaging over $w \sim v$ with weight $\nu(v, w)$ and applying \cref{eq:delta-average} gives
    \[
        \sum_{j=1}^k \Erg^v(f_j) \le 2 \delta.
    \]
    Since this holds for every vertex $v \in V(\Gamma)$, we have, by~\cref{eq:pythagoras},
    \[
        \sum_{j=1}^k \|f_j\|_{n,v}^2 =  \frac1n \sum_{i=1}^n
            \E\left[ \sum_{j=1}^k \Erg^{X^v_{i-1}}(f_j)\right]
        \le 2 \delta.
    \]
    Taking the limit $n \to \U$, it follows that $k \le 2 \delta$, which proves \cref{eq:main-delta-weak}.

    \begin{remark}%
        \label{rem:convergence}
        A posteriori, the forms $\ip\cdot\cdot_{n,v}$ actually converge, so the choice of ultrafilter $\U$ was in fact immaterial.
        Indeed, let $G\le\Aut(\Gamma)$ be a group acting transitively on $V(\Gamma)$ and preserving the edge weights.
        By \Cref{lem:norm-root-independence}, $G$ preserves $\ip\cdot\cdot_\U$.
        By finite-dimensionality of $W$, the image of $G$ in the orthogonal group $O(W,\ip\cdot\cdot_\U)$ has compact closure $K$.
        The forms $\Erg^v$ ($v \in V(\Gamma)$) lie in a single $K$-orbit $\Omega$, so they have the same $K$-average: call it $\Erg$.
        Let $C$ be the closed convex hull of $\Omega$.
        Then $\Erg$ is the unique $K$-fixed point of $C$, and hence the unique $G$-fixed point of $C$.
        Now $C$ contains $\ip\cdot\cdot_{n,v}$ by \cref{eq:pythagoras}, and the proof of \Cref{lem:norm-root-independence} shows that any limit point of $\ip\cdot\cdot_{n,v}$ is $G$-invariant, and hence equal to $\Erg$.
        Since $C$ is compact, it follows that $\ip\cdot\cdot_{n,v}$ converges to $\Erg$.
    \end{remark}

\ifstationaryappendix
  \input{stationary-random-environments}
\fi

\bibliography{refs}
\end{document}

%% file: stationary-random-environments.tex
\appendix
\section{Stationary random environments}
\label{sec:stationary-environments}

The preceding argument extends to stationary random environments.  We use the
terminology of~\cite{BDKY-disorder}.  A \emph{rooted environment} is a triple
$(P,\mathsf X,\rho)$, where $\mathsf X$ is a countable set, $P$ is the
transition kernel of an irreducible Markov chain on $\mathsf X$, and
$\rho\in\mathsf X$.  Rooted environments are considered up to
root-preserving bijections that preserve the transition kernel.
The law of a rooted environment is \emph{stationary} if
\[
    (P,\mathsf X,\rho)
    \quad\text{and}\quad
    (P,\mathsf X,X_1)
\]
have the same distribution, where, conditionally on the environment, $X_1$
has law $P(\rho,\cdot)$.  Equivalently, the law is invariant under the
rerooting Markov operator
\[
    Q\Phi(P,\mathsf X,x)
    =\sum_yP(x,y)\Phi(P,\mathsf X,y).
\]
The stationary law is \emph{ergodic} if every integrable $Q$-invariant
function of the rooted environment is almost surely constant.

Write $N_P(x)=\{y:P(x,y)>0\}$.  We assume throughout that there is
$r<\infty$ such that, almost surely,
\begin{equation}
    \label{eq:stationary-bounded-geometry}
    |N_P(x)|\le r
\end{equation}
for every $x\in\mathsf X$.  A real-valued function on $\mathsf X$ is
\emph{harmonic} if $Pf=f$, and \emph{Lipschitz} if
\[
    \Lip{f}:=\sup_{P(x,y)>0}|f(y)-f(x)|<\infty.
\]
Let $\H(P,\mathsf X)$ be the space of Lipschitz harmonic functions.  Notice
that no reversibility or ellipticity assumption is made, and that $r$ does not
occur in the conclusion below.

We write $\mathbb E$ for expectation over the environment and $\E_x$ for
quenched expectation for the chain started at $x$.  Put
\[
    \mathbf H_n(P,\mathsf X,x)=H(P^n(x,\cdot)),
    \qquad
    H_n=\mathbb E[\mathbf H_n(P,\mathsf X,\rho)],
    \qquad
    h_n=H_n-H_{n-1}.
\]

\begin{theorem}
    \label{thm:stationary-environment}
    Let $(P,\mathsf X,\rho)$ be a stationary environment satisfying
    \eqref{eq:stationary-bounded-geometry}, and put
    \[
        \delta=\liminf_{n\to\infty}nh_n.
    \]
    If $\delta<\infty$, then $\H(P,\mathsf X)$ is finite-dimensional almost
    surely, and
    \[
        \mathbb E\bigl[\dim\H(P,\mathsf X)\bigr]\le 2\delta+1.
    \]
    If the stationary law is ergodic, then
    \[
        \dim\H(P,\mathsf X)\le 2\delta+1
    \]
    almost surely.
\end{theorem}

Before proving the theorem, let us record an immediate growth consequence.
Let
\[
    B_x(n)=\{y:P^m(x,y)>0\text{ for some }0\le m\le n\}.
\]
Since $H_n\le\mathbb E[\log|B_\rho(n)|]$, the same summation argument as in
\eqref{eq:nh-bound} gives
\[
    \delta\le d_{\mathrm{av}},
    \qquad
    d_{\mathrm{av}}:=\liminf_{n\to\infty}
       \frac{\mathbb E[\log|B_\rho(n)|]}{\log n}.
\]
Thus \Cref{thm:stationary-environment} gives
\[
    \mathbb E\bigl[\dim\H(P,\mathsf X)\bigr]\le2d_{\mathrm{av}}+1.
\]
The factor $2$ can be removed under the stronger, quenched hypotheses in
\Cref{cor:stationary-uniform-growth} below.

\begin{proof}[Proof of \Cref{thm:stationary-environment}]
    For a fixed environment and $x\in\mathsf X$, let
    \[
        \iota_n(x)=I_x[X_n;X_1].
    \]
    The Markov property gives
    \[
        \iota_n(x)
        =\mathbf H_n(P,\mathsf X,x)
        -\sum_yP(x,y)\mathbf H_{n-1}(P,\mathsf X,y),
    \]
    and stationarity therefore gives
    \[
        \mathbb E[\iota_n(\rho)]=h_n.
    \]
    This is also \cite{BDKY-disorder}*{Lemma~9}, in mutual-information form.
    Data processing shows that $\iota_n(x)$
    decreases with $n$.  Hence $(h_n)$ is nonnegative and decreasing.  Since
    $\delta<\infty$, we have $h_n\to0$.  Moreover,
    \[
        0\le\iota_n(\rho)
        \le\mathbf H_1(P,\mathsf X,\rho)\le\log r.
    \]
    Thus, by dominated convergence, the decreasing limit of
    $\iota_n(\rho)$ has expectation zero.  Consequently
    \[
        \iota_n(x)\longrightarrow0
    \]
    almost surely, simultaneously for every $x\in\mathsf X$.  Here and below
    we use the following elementary consequence of stationarity and
    irreducibility: a property of a rooted environment which holds almost
    surely at $\rho$ holds almost surely at every $x\in\mathsf X$.

    Choose $2\le n_1<n_2<\cdots$ such that
    $n_i h_{n_i}\to\delta$, and put
    \[
        a_i(x)=n_i\iota_{n_i}(x).
    \]
    The random variables $a_i(\rho)$ are bounded in $L^1$.  Set
    \[
        A_N(x):=\frac1N\sum_{i=1}^Na_i(x).
    \]
    By Koml\'os's theorem~\cite{komlos}, after passing to a subsequence we may
    assume that $A_N(\rho)\to A(\rho)$ almost surely.  Stationarity and
    irreducibility promote this convergence to every root $x$; write the
    corresponding limit as $A(x)$.  Moreover,
    \[
        \mathbb E[A_N(\rho)]
        =\frac1N\sum_{i=1}^Nn_i h_{n_i}\longrightarrow\delta,
    \]
    so Fatou's lemma gives
    \[
        \mathbb E[A(\rho)]\le\delta.
    \]

    Fix an environment for which these conclusions hold.  For real-valued
    harmonic functions $f_1,f_2$, define, for $n\ge1$,
    \[
        \Erg_n^x(f_1,f_2)
        =\E_x\left[
          (f_1(X_n)-f_1(X_{n-1}))
          (f_2(X_n)-f_2(X_{n-1}))
        \right],
    \]
    and, for $n\ge1$,
    \[
        \ip{f_1}{f_2}_{n,x}
        =\frac1n\E_x\left[
          (f_1(X_n)-f_1(x))(f_2(X_n)-f_2(x))
        \right].
    \]
    As in the main text, we abbreviate $\Erg_1^x$ to $\Erg^x$, write
    $\Erg_n^x(f)=\Erg_n^x(f,f)$, and let $\|\cdot\|_{n,x}$ be the seminorm
    induced by $\ip\cdot\cdot_{n,x}$.  Martingale orthogonality gives
    \begin{equation}
        \label{eq:stationary-pythagoras}
        \ip{f_1}{f_2}_{n,x}
        =\frac1n\sum_{m=1}^n\Erg_m^x(f_1,f_2).
    \end{equation}
    In particular, $\|f\|_{n,x}\le\Lip{f}$.

    We next construct a limiting inner product.  For $P(x,y)>0$, put
    \[
        \kappa_n(x,y)
        =\KL{P^{n-1}(y,\cdot)}{P^n(x,\cdot)}.
    \]
    By \eqref{eq:mutual-info-and-KL},
    \[
        \iota_n(x)=\sum_yP(x,y)\kappa_n(x,y).
    \]
    In particular,
    \[
        \kappa_n(x,y)\le \frac{\iota_n(x)}{P(x,y)}\longrightarrow0
        \qquad(P(x,y)>0).
    \]
    Fix a Lipschitz harmonic function $f$ and put
    $F(z)=\Erg^z(f)$.  Thus $0\le F\le\Lip{f}^2$.  Applying
    \Cref{lem:KL-bound} to the laws $P^{n-1}(y,\cdot)$ and
    $P^n(x,\cdot)$, with test function $F$, gives
    \[
        |\Erg_n^y(f)-\Erg_{n+1}^x(f)|^2
        \le2\kappa_n(x,y)\Lip{f}^4\longrightarrow0.
    \]
    Moreover, \eqref{eq:stationary-pythagoras} gives
    \[
        |\|f\|_{n,x}^2-\|f\|_{n,y}^2|
        \le \frac{2\Lip{f}^2}{n}
        +\frac1n\sum_{m=1}^{n-1}
          |\Erg_{m+1}^x(f)-\Erg_m^y(f)|.
    \]
    It follows that
    \[
        |\|f\|_{n,x}^2-\|f\|_{n,y}^2|\longrightarrow0
        \qquad\text{whenever }P(x,y)>0.
    \]

    For $N\ge1$, put
    \[
        \ip{f_1}{f_2}^{\mathrm{av}}_{N,x}
        =\frac1N\sum_{i=1}^N\ip{f_1}{f_2}_{n_i,x}.
    \]
    Let $\U$ be a nonprincipal ultrafilter and define
    \[
        \ip{f_1}{f_2}_{\U,x}
        =\lim_{N\to\U}\ip{f_1}{f_2}^{\mathrm{av}}_{N,x}.
    \]
    The preceding comparison, Ces\`aro averaging, and irreducibility show
    that this bilinear form does not depend on $x$; denote it by
    $\ip{f_1}{f_2}_\U$, and put
    \[
        \|f\|_\U=\ip{f}{f}_\U^{1/2}.
    \]

    We now compare this seminorm with the edge functionals.  For
    $P(x,y)>0$, define
    \[
        b_i(x,y)=n_i\kappa_{n_i}(x,y),
        \qquad
        B_N(x,y)=\frac1N\sum_{i=1}^Nb_i(x,y).
    \]
    Since
    \[
        A_N(x)=\sum_yP(x,y)B_N(x,y)
    \]
    and $A_N(x)\to A(x)$, the sequence $B_N(x,y)$ is bounded.  We may
    therefore put
    \[
        \delta_{xy}=\lim_{N\to\U}B_N(x,y).
    \]
    As $N_P(x)$ is finite, we have
    \begin{equation}
        \label{eq:stationary-delta-average}
        A(x)=\sum_yP(x,y)\delta_{xy}.
    \end{equation}

    \begin{lemma}
        \label{lem:stationary-edge-control}
        If $P(x,y)>0$, then every Lipschitz harmonic function $f$ satisfies
        \[
            (f(y)-f(x))^2\le2\delta_{xy}\|f\|_\U^2.
        \]
    \end{lemma}
    \begin{proof}
        Put $\Delta=f(y)-f(x)$ and
        \[
            c_i=\frac1{n_i}\left(
                \frac13\E_y[(f(X_{n_i-1})-f(x))^2]
                +\frac23\E_x[(f(X_{n_i})-f(x))^2]
            \right).
        \]
        Harmonicity gives
        \[
            c_i
            =\frac13\left(
                \frac{n_i-1}{n_i}\|f\|_{n_i-1,y}^2
                +\frac{\Delta^2}{n_i}
            \right)
            +\frac23\|f\|_{n_i,x}^2.
        \]
        By \eqref{eq:stationary-pythagoras},
        \[
            \frac{n_i-1}{n_i}\|f\|_{n_i-1,y}^2
            =\|f\|_{n_i,y}^2-\frac1{n_i}\Erg_{n_i}^y(f).
        \]
        Since $\Erg_{n_i}^y(f)$ and $\Delta^2$ are at most
        $\Lip{f}^2$, the root comparison above therefore shows that
        \[
            c_i-\|f\|_{n_i,x}^2\longrightarrow0.
        \]
        Consequently,
        \begin{equation}
            \label{eq:stationary-ci-average}
            \lim_{N\to\U}\frac1N\sum_{i=1}^Nc_i=\|f\|_\U^2.
        \end{equation}

        Apply \Cref{lem:KL-bound} to the laws
        $P^{n_i-1}(y,\cdot)$ and $P^{n_i}(x,\cdot)$, with test function
        $f-f(x)$.  By harmonicity,
        \[
            \Delta^2\le2b_i(x,y)c_i.
        \]
        Hence Cauchy--Schwarz gives
        \[
            B_N(x,y)\left(\frac1N\sum_{i=1}^Nc_i\right)
            \ge
            \left(\frac1N\sum_{i=1}^N\sqrt{b_i(x,y)c_i}\right)^2
            \ge\frac{\Delta^2}{2}.
        \]
        Taking $N\to\U$ and using \eqref{eq:stationary-ci-average} proves
        the claim.
    \end{proof}

    The lemma shows that $\ip\cdot\cdot_\U$ is nondegenerate modulo
    constants: if $\|f\|_\U=0$, then $f(y)=f(x)$ whenever $P(x,y)>0$, and
    irreducibility implies that $f$ is constant.  Thus it defines an inner
    product on
    \[
        W=\H(P,\mathsf X)/\R.
    \]

    Stationarity makes $Q$ a positive contraction on both $L^1$ and
    $L^\infty$, preserving expectation.  The Dunford--Schwartz pointwise
    ergodic theorem~\cite{dunford-schwartz} therefore gives a nonnegative,
    integrable, $Q$-invariant random variable $\bar A$ such that
    \begin{equation}
        \label{eq:root-ergodic-average}
        \frac1n\sum_{m=0}^{n-1}Q^mA(P,\mathsf X,\rho)
        \longrightarrow\bar A(P,\mathsf X,\rho)
    \end{equation}
    almost surely.  Each average on the left has expectation
    $\mathbb E[A(\rho)]$, so Fatou's lemma gives
    \begin{equation}
        \label{eq:Fatou-Abar}
        \mathbb E[\bar A]\le\mathbb E[A(\rho)]\le\delta.
    \end{equation}

    We can now estimate the dimension.  Let $f_1,\ldots,f_k\in W$ be
    orthonormal with respect to $\ip\cdot\cdot_\U$, and choose
    representatives, still denoted $f_1,\ldots,f_k$.  For $P(x,y)>0$, let
    $\phi_{xy}$ be the edge functional
    \[
        \phi_{xy}(f)=f(y)-f(x).
    \]
    By \Cref{lem:stationary-edge-control},
    $\|\phi_{xy}\|_{W^*}^2\le2\delta_{xy}$.  Bessel's inequality therefore gives
    \[
        \sum_{j=1}^k(f_j(y)-f_j(x))^2
        =\sum_{j=1}^k\phi_{xy}(f_j)^2
        \le2\delta_{xy}.
    \]
    Averaging over $y$ with weights $P(x,y)$ and using
    \eqref{eq:stationary-delta-average}, we obtain
    \begin{equation}
        \label{eq:stationary-local-trace-bound}
        \sum_{j=1}^k\Erg^x(f_j)\le2A(x).
    \end{equation}

    Finally, \eqref{eq:stationary-pythagoras} and
    \eqref{eq:stationary-local-trace-bound} give
    \begin{align*}
        \sum_{\ell=1}^k
          \ip{f_\ell}{f_\ell}^{\mathrm{av}}_{N,\rho}
        &=\frac1N\sum_{j=1}^N\frac1{n_j}
          \sum_{m=0}^{n_j-1}
          \E_\rho\left[
            \sum_{\ell=1}^k\Erg^{X_m}(f_\ell)
          \right]\\
        &\le\frac2N\sum_{j=1}^N\frac1{n_j}
          \sum_{m=0}^{n_j-1}Q^mA(P,\mathsf X,\rho).
    \end{align*}
    By \eqref{eq:root-ergodic-average}, the right-hand side tends to
    $2\bar A$.  Taking the ultralimit on the left gives
    \[
        k\le2\bar A.
    \]
    Since the finite orthonormal family was arbitrary,
    \(
        \dim W\le2\bar A
    \)
    almost surely.  Taking expectations and using \eqref{eq:Fatou-Abar}
    proves
    \[
        \mathbb E[\dim\H(P,\mathsf X)]
        =\mathbb E[\dim W]+1\le2\delta+1.
    \]
    If the stationary law is ergodic then $\bar A$ is almost surely constant,
    and the asserted almost-sure bound follows as well.
\end{proof}

We now give a sharp growth formulation under stronger assumptions.  If $P$ is
reversible, its support graph is undirected and the sets $B_x(R)$ defined above
are precisely its metric balls; write $d_P$ for the corresponding graph
distance.

\begin{corollary}
    \label{cor:stationary-uniform-growth}
    Let $(P,\mathsf X,\rho)$ be a stationary environment satisfying
    \eqref{eq:stationary-bounded-geometry}.  Assume in addition that, almost
    surely, $P$ is reversible with respect to a positive measure $\pi$ and
    that there is a deterministic $C_\pi<\infty$ such that
    \[
        C_\pi^{-1}\le\frac{\pi(y)}{\pi(x)}\le C_\pi
        \qquad(x,y\in\mathsf X).
    \]
    Define the uniform upper growth degree by
    \[
        d=\inf\left\{s\ge0:
        \begin{array}{l}
        \text{there is a deterministic $C_s<\infty$ such that, almost surely,}\\[-2pt]
        |B_x(R)|\le C_s(1+R)^s\quad\text{for every $x\in\mathsf X$ and $R\ge0$}
        \end{array}
        \right\}.
    \]
    If $d<\infty$, then
    \[
        \mathbb E\bigl[\dim\H(P,\mathsf X)\bigr]\le d+1.
    \]
    If the stationary law is ergodic, then
    \[
        \dim\H(P,\mathsf X)\le d+1
    \]
    almost surely.
\end{corollary}

\begin{proof}
    Fix $s>d$ and a corresponding constant $C_s$.  The
    Carne--Varopoulos bound~\cite{carne} gives
    \begin{equation}
        \label{eq:stationary-carne-varopoulos}
        P^n(x,y)
        \le2\sqrt{\frac{\pi(y)}{\pi(x)}}
        \exp\br{-\frac{d_P(x,y)^2}{2n}}
        \le2C_\pi^{1/2}\exp\br{-\frac{d_P(x,y)^2}{2n}}.
    \end{equation}
    Fix $K>2s$ and, for $n\ge2$, put
    \[
        R_n=\ceil{\sqrt{Kn\log n}}.
    \]
    Since $X_n$ is supported on $B_x(n)$,
    \eqref{eq:stationary-carne-varopoulos} and the uniform volume bound give,
    uniformly in the environment and in $x$,
    \[
        q_n(x):=\P_x(X_n\notin B_x(R_n))
        \le2C_\pi^{1/2}|B_x(n)|e^{-R_n^2/(2n)}
        =O(n^{s-K/2})=o(1).
    \]
    Splitting the entropy according as $X_n$ belongs to $B_x(R_n)$ gives
    \begin{align*}
        \mathbf H_n(P,\mathsf X,x)
        &\le H((1-q_n(x),q_n(x)))
          +(1-q_n(x))\log|B_x(R_n)|\\
        &\qquad+q_n(x)\log|B_x(n)|\\
        &\le \left(\frac{s}{2}+o(1)\right)\log n.
    \end{align*}
    This estimate is uniform, so the same bound holds for $H_n$.  Since
    $(h_n)$ is nonnegative and decreasing, the summation argument used in
    \eqref{eq:nh-bound} yields
    \[
        \delta\le\liminf_{n\to\infty}\frac{H_n}{\log n}\le\frac{s}{2}.
    \]
    Letting $s\downarrow d$ and applying \Cref{thm:stationary-environment}
    proves the corollary.
\end{proof}

\begin{remark}
    The hypotheses of \Cref{cor:stationary-uniform-growth} hold for the
    degree-biased stationary version of the infinite supercritical
    bond-percolation cluster in $\Z^d$, equipped with simple random walk: one
    may take $\pi(x)=\deg(x)$, while every intrinsic ball is contained in the
    corresponding lattice ball.
\end{remark}

%% file: vertex-transitive.bbl
\begin{bibdiv}
\begin{biblist}

\bib{alexopoulos}{article}{
      author={Alexopoulos, Georgios~K.},
       title={Random walks on discrete groups of polynomial volume growth},
        date={2002},
        ISSN={0091-1798},
     journal={Ann. Probab.},
      volume={30},
      number={2},
       pages={723\ndash 801},
         url={https://doi.org/10.1214/aop/1023481007},
      review={\MR{1905856}},
}

\bib{ABGK}{article}{
      author={Amir, Gideon},
      author={Blachar, Guy},
      author={Gerasimova, Maria},
      author={Kozma, Gady},
       title={Lipschitz harmonic functions on vertex-transitive graphs},
        date={2024},
     journal={Electron. Commun. Probab.},
      volume={29},
       pages={Paper No. 21, 4},
      review={\MR{4756365}},
}

\bib{blachar2026}{article}{
      author={{Blachar}, Guy},
       title={{Small entropy doubling for random walks and polynomial growth}},
        date={2026-04},
     journal={arXiv e-prints},
      eprint={2604.08490},
}

\bib{BDKY-disorder}{article}{
      author={Benjamini, Itai},
      author={Duminil-Copin, Hugo},
      author={Kozma, Gady},
      author={Yadin, Ariel},
       title={Disorder, entropy and harmonic functions},
        date={2015},
        ISSN={0091-1798},
     journal={Ann. Probab.},
      volume={43},
      number={5},
       pages={2332\ndash 2373},
         url={https://doi.org/10.1214/14-AOP934},
      review={\MR{3395464}},
}

\bib{BDCKY}{article}{
      author={Benjamini, Itai},
      author={Duminil-Copin, Hugo},
      author={Kozma, Gady},
      author={Yadin, Ariel},
       title={Minimal growth harmonic functions on lamplighter groups},
        date={2017},
     journal={New York J. Math.},
      volume={23},
       pages={833\ndash 858},
         url={https://nyjm.albany.edu/j/2017/23_833.html},
      review={\MR{3690233}},
}

\bib{carne}{article}{
      author={Carne, T.~K.},
       title={A transmutation formula for {M}arkov chains},
        date={1985},
     journal={Bull. Sci. Math. (2)},
      volume={109},
      number={4},
       pages={399\ndash 405},
      review={\MR{837740}},
}

\bib{EM-growth}{article}{
      author={Eberhard, Sean},
      author={Manners, Freddie},
       title={An improved finitary {G}romov theorem},
        note={In preparation},
}

\bib{EM-growth-lean}{misc}{
      author={Eberhard, Sean},
      author={Manners, Freddie},
       title={seaneberhard/finitary-gromov-lean: {F}initary {G}romov {L}ean
  project},
   publisher={Zenodo},
        date={2026},
         url={https://doi.org/10.5281/zenodo.25287962},
  note={\href{https://doi.org/10.5281/zenodo.25287962}{10.5281/zenodo.25287962}},
}

\bib{gray}{book}{
      author={Gray, Robert~M.},
       title={Entropy and information theory},
   publisher={Springer-Verlag, New York},
        date={1990},
        ISBN={0-387-97371-0},
         url={https://doi.org/10.1007/978-1-4757-3982-4},
      review={\MR{1070359}},
}

\bib{gromov}{article}{
      author={Gromov, Mikhael},
       title={Groups of polynomial growth and expanding maps},
        date={1981},
        ISSN={0073-8301},
     journal={Inst. Hautes \'{E}tudes Sci. Publ. Math.},
      number={53},
       pages={53\ndash 73},
         url={http://www.numdam.org/item?id=PMIHES_1981__53__53_0},
      review={\MR{623534}},
}

\bib{gupta_2026_25223354}{misc}{
      author={Gupta, Anish},
       title={Log-squared and stretched-exponential one-radius growth gaps for
  finitely generated groups},
   publisher={Zenodo},
        date={2026},
  note={\href{https://doi.org/10.5281/zenodo.25223354}{10.5281/zenodo.25223354}},
}

\bib{kleiner}{article}{
      author={Kleiner, Bruce},
       title={A new proof of {G}romov's theorem on groups of polynomial
  growth},
        date={2010},
        ISSN={0894-0347,1088-6834},
     journal={J. Amer. Math. Soc.},
      volume={23},
      number={3},
       pages={815\ndash 829},
         url={https://doi.org/10.1090/S0894-0347-09-00658-4},
      review={\MR{2629989}},
}

\bib{lalley}{book}{
      author={Lalley, Steven~P.},
       title={Random walks on infinite groups},
      series={Graduate Texts in Mathematics},
   publisher={Springer, Cham},
        date={2023},
      volume={297},
        ISBN={978-3-031-25631-8; 978-3-031-25632-5},
         url={https://doi.org/10.1007/978-3-031-25632-5},
      review={\MR{4628024}},
}

\bib{lyons-oveis-gharan}{article}{
      author={Lyons, Russell},
      author={Oveis~Gharan, Shayan},
       title={Sharp bounds on random walk eigenvalues via spectral embedding},
        date={2018},
        ISSN={1073-7928,1687-0247},
     journal={Int. Math. Res. Not. IMRN},
      number={24},
       pages={7555\ndash 7605},
         url={https://doi.org/10.1093/imrn/rnx082},
      review={\MR{3892273}},
}

\bib{lee--peres}{article}{
      author={Lee, James~R.},
      author={Peres, Yuval},
       title={Harmonic maps on amenable groups and a diffusive lower bound for
  random walks},
        date={2013},
        ISSN={0091-1798},
     journal={Ann. Probab.},
      volume={41},
      number={5},
       pages={3392\ndash 3419},
         url={https://doi.org/10.1214/12-AOP779},
      review={\MR{3127886}},
}

\bib{MPTY}{article}{
      author={Meyerovitch, Tom},
      author={Perl, Idan},
      author={Tointon, Matthew},
      author={Yadin, Ariel},
       title={Polynomials and harmonic functions on discrete groups},
        date={2017},
        ISSN={0002-9947},
     journal={Trans. Amer. Math. Soc.},
      volume={369},
      number={3},
       pages={2205\ndash 2229},
         url={https://doi.org/10.1090/tran/7050},
      review={\MR{3581232}},
}

\bib{ozawa}{article}{
      author={Ozawa, Narutaka},
       title={A functional analysis proof of {G}romov's polynomial growth
  theorem},
        date={2018},
        ISSN={0012-9593},
     journal={Ann. Sci. \'{E}c. Norm. Sup\'{e}r. (4)},
      volume={51},
      number={3},
       pages={549\ndash 556},
         url={https://doi.org/10.24033/asens.2360},
      review={\MR{3831031}},
}

\bib{shalom-tao}{article}{
      author={Shalom, Yehuda},
      author={Tao, Terence},
       title={A finitary version of {G}romov's polynomial growth theorem},
        date={2010},
        ISSN={1016-443X},
     journal={Geom. Funct. Anal.},
      volume={20},
      number={6},
       pages={1502\ndash 1547},
         url={https://doi.org/10.1007/s00039-010-0096-1},
      review={\MR{2739001}},
}

\bib{trofimov}{article}{
      author={Trofimov, V.~I.},
       title={Graphs with polynomial growth},
        date={1984},
        ISSN={0368-8666},
     journal={Mat. Sb. (N.S.)},
      volume={123(165)},
      number={3},
       pages={407\ndash 421},
      review={\MR{735714}},
}

\end{biblist}
\end{bibdiv}
